\documentclass[11pt]{amsart}
\usepackage {amsmath, amssymb, amscd, mathrsfs, amsthm, stmaryrd,  bbm, diagbox, enumerate, slashed, graphicx, color, subfig, transparent, comment, float}
\usepackage[dvipsnames]{xcolor}
\usepackage{url, hyperref}
\usepackage{footmisc}
\usepackage{tikz-cd}
\usepackage[margin=1.2in]{geometry}

\usepackage{todonotes}

\newtheorem{theorem}{Theorem}[section]
\newtheorem{proposition}[theorem]{Proposition}
\newtheorem{corollary}[theorem]{Corollary}
\newtheorem{lemma}[theorem]{Lemma}

\newtheorem{definition}[theorem]{Definition}
\theoremstyle{remark}

\theoremstyle{definition}

\newtheorem {remark}[theorem]{Remark}

\newcommand{\RHT}{\mathrm{RHT}}
\newcommand{\LHT}{\mathrm{LHT}}
\newcommand{\kRHT}{\#k \mathrm{RHT}}
\newcommand{\mRHT}{\#m \mathrm{RHT}}
\newcommand{\Wh}[1]{Wh_0^+(#1)}
\newcommand{\Wha}[1]{Wh_n^+(#1)}
\newcommand{\Who}[1]{Wh_0^-(#1)}
\newcommand{\Whn}[1]{Wh_{n}^-(#1)}

\newcommand{\Arf}{{\rm Arf}}

\newcommand{\Z}{\mathbb{Z}}
\newcommand{\R}{\mathbb{R}}

\newcommand{\CP}{\mathbb{CP}^2}

\newcommand{\nCPbar}{\# n \overline{\mathbb{CP}}^2}
\newcommand{\barCP}{\overline{\mathbb{CP}}^2}

\begin{document}
\title{Slicing in Symplectic 4-Manifolds}

\author{Kai Nakamura}
\address{Department of Mathematics, Stanford University\\
Stanford, CA 94305, USA.}
\email {\href{mailto:kainaka@stanford.edu}{kainaka@stanford.edu}}

\author{Qianhe Qin}
\address{Department of Mathematics, California Institute of Technology\\
Pasadena, CA 91125, USA.}
\email{\href{mailto:oohe@caltech.edu}{oohe@caltech.edu}}

\begin{abstract}
We study \(k\)-sliceness of knots, a notion of sliceness with prescribed framing, in a certain class of symplectic four-manifolds, focusing on the K3 surface. We establish a Thurston–Bennequin obstruction and construct smoothly \(k\)-slice knots in K3 for every even \(k\). We also show that the situation for links is quite different: there exist split links that are topologically slice in $K3$ but not smoothly slice.
\end{abstract}
\maketitle

\section{Introduction}

A recent approach to understanding exotic $4$-manifolds that has gained
interest is via the knots slice in them. This is most prominent in the
following tantalizing approach to exhibiting an exotic $4$-sphere $X$:
find a knot that is slice in
$X^\circ=X\setminus\operatorname{int}(B^4)$, but not slice in the
standard $4$-ball. This was unsuccessfully attempted first in
\cite{Man_and_Machine} and more recently in \cite{zero_surg_exotic}.
However, a variation of this was more effectively implemented for
$K3\#\barCP$. Manolescu--Marengon--Piccirillo showed that $H$-sliceness,
that is null-homologous sliceness, smoothly distinguishes $K3\#\barCP$
from $3\CP\#20\barCP$ \cite{MMP}. Similarly, the second author
considered constructing an exotic $\nCPbar$ by using $k$-sliceness
\cite{Qianhe_RBG}. Let $X$ be a closed $4$-manifold and
$X^\circ=X\setminus\operatorname{int}(B^4)$. If $D$ is a smoothly,
properly embedded disk in $X^\circ$, then $D$ has a tubular
neighborhood $\nu(D)\cong D\times\R^2$ and a parallel push-off
$D^*=D\times\{\mathrm{pt}\}$. This defines a framing
$K^*=\partial D^*$ of $K=\partial D$. We typically refer to this
framing using the corresponding framing coefficient leading to the
definition of $k$-sliceness.

\begin{definition}
Let $K$ be a knot in $S^3$, $k\in\Z$, and $X$ be a closed
$4$-manifold. $K$ is said to be $k$-slice in $X$ if there is a smooth,
properly embedded disk $D\subset X^\circ$ that induces the
$k$-framing on $K$ (or equivalently $[D]\cdot[D]=-k$).
\end{definition}

The notion of $k$-sliceness was introduced by the first author to study
how zero surgery homeomorphisms relate sliceness of a pair of knots
\cite{trace_emb_zero}. In that setting $k$-sliceness already proved
useful; it is of further interest as an intermediate notion between
sliceness and $H$-sliceness in a $4$-manifold. For example, every knot
with unknotting number at most $21$ is slice in the $K3$ surface
\cite{MM} and it is unknown if there is a knot not slice in $K3$ or
$2\barCP$. The second author studied obstructions to $k$-sliceness in
$\nCPbar$ \cite{Qianhe_RBG}. Here we study how $k$-sliceness behaves
in symplectic $4$-manifolds. Recall that the maximal
Thurston--Bennequin number $TB(K)\in\Z$ is the largest
Thurston--Bennequin number $tb(\mathcal K)$ of all Legendrian
representatives $\mathcal K$ of $K$.

\begin{theorem}\label{thm:tb}
Let $X$ be a closed, symplectic $4$-manifold with $b_1(X)=0$ and $b_2^+(X)\equiv 3\pmod{4}$. 
If a knot $K\subset S^3$ is $k$-slice in $X$, then $k>TB(K)$.
\end{theorem}

This generalizes the result of Iida--Mukherjee--Taniguchi~\cite{IMT}
that $k$-sliceness in $X$ implies $k>0$ when $TB(K)>0$. Our work provides
a more topological proof that relies on
self-intersection numbers of spheres and embeddings of Stein surfaces.
More interestingly, this obstruction to $k$-sliceness coincides
with that of Ren--Willis in the case of non-vanishing skein lasagna
invariants \cite{lasagna_s_inv}. Ren--Willis used their obstruction
to show that the skein lasagna invariants of $S^2\times S^2$ vanish.
The above theorem shows that the Ren--Willis approach cannot be used
to conclude the vanishing of the skein lasagna invariants of many
symplectic $4$-manifolds and provides evidence towards the
non-vanishing of these invariants.

The investigations into $H$-sliceness were prompted by the possibility
of detecting and constructing exotic $\nCPbar$ \cite{zero_surg_exotic}.
The second author considered the possibility of extending this idea
using $k$-sliceness \cite{Qianhe_RBG}. It immediately follows from
Theorem~\ref{thm:tb} that for any $k\in\Z$, $k$-sliceness smoothly
distinguishes a pair of $4$-manifolds. Observe that since the double
$X_k(K)\cup -X_k(K)$ of any knot trace is diffeomorphic to
$S^2\times S^2$ or $\CP\#\barCP$, every knot trace $-X_k(K)$ embeds
in $S^2\times S^2\#\barCP\cong \CP\#2\barCP$. By the framed trace
embedding lemma \cite[Lemma~2.7]{trace_emb_zero}, every knot is
$k$-slice in a $4$-manifold containing $\CP\# 2 \barCP$ as a connected
summand.

\begin{corollary}\label{cor:exotik}\label{cor:kslice_exotic}
For each integer $k\in\Z$, there exist smooth, homeomorphic
$4$-manifolds $X$ and $X'$ and a knot $K\subset S^3$ that is $k$-slice
in $X$ but not in $X'$. For example, one can take
$X=3\CP\#20\barCP$, $X'=K3\#\barCP$, and any knot $K$ with
$TB(K)>k$. In particular, one may take connected sums of right-handed trefoils.
\end{corollary}

The above corollary establishes that $k$-sliceness smoothly distinguishes
exotic $4$-manifolds. Prior to this, one could see from the
adjunction inequality for symplectic $4$-manifolds that $k$-sliceness
distinguishes exotic $4$-manifolds for $k<0$. The above corollary also
establishes knots that are topologically, but not smoothly $k$-slice
in $K3\#\barCP$. The $K3$ surface is a primary $4$-manifold of interest
with regard to these slicing questions. 
We can also find such topologically, but not smoothly $k$-slice knots in $K3$ and infinitely many such knots.

\begin{theorem}\label{thm:topk}
For each even integer $k\in2\Z$, there exists an infinite family of
knots that are topologically $k$-slice but not smoothly $k$-slice in
$K3$, and which are linearly independent in the concordance group.
\end{theorem}

Note that, since $K3$ is even, the question of $k$-sliceness is only of interest for $k \in 2 \Z$.
Even for the unknot, determining $k$-sliceness in $K3$ is non-trivial.
This is equivalent to determining the self intersection numbers of spheres in $K3$ which remains open \cite{SS}.
Here we exhibit knots that are $k$-slice in $K3$ for arbitrary even $k \in 2\Z$.

\begin{theorem}\label{thm:cable}
For each even integer $k\in2\Z$, there exists a knot that is $k$-slice
in $K3$. More precisely, for every integer $n\ne0$, the mirror of the
$(n,1)$-cable of the right-handed trefoil is $(2-2n)$-slice in $K3$.
For $n=0$, the unknot is $2$-slice in $K3$.
\end{theorem}

Moreover, there are infinitely many such $k$-slice knots distinct up to concordance.

\begin{theorem}\label{thm:manyk}
For each even integer $k\in2\Z$, there exists an infinite
family of smoothly $k$-slice knots in $K3$ that is linearly
independent in the smooth concordance group.
\end{theorem}

\begin{theorem}\label{thm:slicenotk}
For each integer $k\in\Z$, there exists a knot that is slice in $K3$
but not $k$-slice in $K3$.
\end{theorem}

Manolescu--Marengon--Piccirillo asked if there is a knot that is not
slice in $K3$ \cite{MMP} (also see Problem~4.42 of the $K3$ list
\cite{K3list}). Marengon and Mihajlovi\'c showed that all knots with
unknotting number at most $21$ are slice in $K3$ \cite{MM}. In light
of Marengon and Mihajlovi\'c, it seems the problem of finding a knot
not slice in $K3$ is difficult as ``most'' knots of interest will be
slice already in $K3$. Here we approach this problem from the
perspective of links instead.
Proposition~3.2 of \cite{MM24} implies that there is a $23$-component
link that is not slice in $K3$.

We first obtain a simple obstruction with twenty components.

\begin{corollary}\label{cor:20}
There is a $20$-component link that is not smoothly slice in $K3$.
\end{corollary}

We improve this significantly and nearly halve the number of
components. In fact, we construct $12$-component split links that are
topologically slice in $S^4$ but not smoothly slice in $K3$, as
illustrated by the explicit examples below.

The main difficulty is getting an upper bound on the slice framing
on a knot. Theorem~\ref{thm:tb} and other obstructions (see \cite{MMP})
generally give lower bounds on the slice framing. An exception to this
generality is work of Viro and Gilmer \cite{Viro,Gilmer},
\cite[Theorem~3.6]{MMP}. Viro--Gilmer, when applied to a knot slice in
$K3$, gives upper and lower bounds on the slice framing
in terms of the Levine--Tristram signature and some other algebraic
data of the $4$-manifold. 

Unfortunately, Viro--Gilmer derived their
obstruction by examining the branched cover and their obstruction requires the homology
class of the slice disk to be divisible by a prime power. Therefore,
the Viro--Gilmer obstruction does not apply to an arbitrary slice disk
and for this reason twelve components are necessary in our argument.

Our twelve-component argument exploits the even intersection form of
$K3$: the mod-$2$ reductions of twelve mutually orthogonal disk classes
cannot be linearly independent in a maximal isotropic subspace, so a
nonempty sum is divisible by two. This allows us to apply the relative
signature and Arf constraints.

Write $J_N$ for the connected sum of $N$ copies of the positive
untwisted Whitehead double of the right-handed trefoil, and write
$rJ_N$ for the split union of $r$ copies of $J_N$. In particular, we
have explicit examples in $K3$.

\begin{corollary}\label{cor:ns}
The split links $12J_{33}$ and $13J_{17}$ are both topologically slice
in $S^4$ (and hence topologically slice in $K3$) but not smoothly slice
in $K3$. Moreover, each component of $13J_{17}$ is smoothly slice in
$K3$.
\end{corollary}

It seems difficult to get non-slice links with fewer components
without upper bounds on the slice framing. Even in the simplest case
the possible slice framing for the unknot in $K3$ is not well
understood. This is equivalent to asking what are the self-intersection
numbers of spheres in $K3$. Finashin and Mikhalkin showed there are
spheres with self-intersection any even integer between $-2$ and
$-86$ \cite{minus86}. Stipsicz and Szab\'o further investigated the
self-intersection number of spheres in $K3$ and conjectured there
should be a bound on these intersection numbers \cite{SS}. Assuming
their conjecture, there is a $2$-component link that is not slice
in $K3$ and this can be upgraded to an equivalence.

\begin{theorem}\label{thm:link}
Let $L_n=T(2,2n)$. The links $L_n$ are smoothly slice in $K3$ for
arbitrarily large positive integers $n$ if and only if $K3$ contains
smoothly embedded $2$-spheres with self-intersection numbers unbounded
below.
\end{theorem}

\medskip
\textbf{Organization of the paper.}
Section~\ref{sec:main} establishes the Thurston–Bennequin obstruction.
Section~\ref{sec:kslice} constructs slice disks and investigates their possible framings.
Section~\ref{sec:links} studies the sliceness of links.

\medskip
\textbf{AI usage.}
We used ChatGPT to assist with proof revisions and exposition. In particular, based on our earlier draft, it helped clarify the gauge-theoretic hypotheses required for our Thurston–Bennequin bound on $k$-sliceness, suggested the slicing spectrum viewpoint, and contributed to the development and refinement of sliceness obstructions for links in K3 and other elliptic surfaces.

\medskip
\textbf{Acknowledgments.}
We thank Anthony Conway and Ciprian Manolescu for helpful conversations.
The authors were partially supported by the Simons Foundation Collaboration
grant New Structures in Low-Dimensional Topology. K.N. was partially supported by NSF grant DMS-2402259.

\section{Obstruction of k-sliceness by TB}\label{sec:main}

In this section, we prove our main obstruction to
$k$-sliceness in symplectic $4$-manifolds.
We first give a proof using embeddings of Stein surfaces
and a Bauer--Furuta obstruction to embedded spheres;
this argument does not require $b_1(X)=0$.
We then present three alternative proofs when
$b_1(X)=0$, using the gauge-theoretic results of
Iida--Konno--Taniguchi \cite{IKT},
Iida--Mukherjee--Taniguchi \cite{IMT}, and Baraglia \cite{Baraglia}.

\begin{lemma}
Let $Z$ be a compact Stein surface.
Then $Z$ embeds in a closed, symplectic $4$-manifold $W$ with $b_1(W)=0$ and $b^+_2(W) \equiv 3 \pmod{4}$.
\label{lemma:stein_embedding}
\end{lemma}
This is a strengthening of Loi-Piergallini suitable for use with Bauer-Furuta invariants \cite{Loi_pier}.
Our approach follows that of Akbulut-Ozbagci using Lefschetz fibrations to construct embeddings of Stein surfaces \cite{Lefsschetz_stein}.
\begin{proof}
By Akbulut-Ozbagci, $Z$ admits a positive allowable Lefschetz fibration $Z \rightarrow D^2$ over the disc.
By closing up the fiber and completing the monodromy of $Z$ to a positive factorization of the identity, $Z$ embeds in a symplectic $4$-manifold $W_0$ as a sub-fibration of a Lefschetz fibration on $W_0$.
By an appropriate fiber sum of $W_0$ (away from $Z$) with a simply connected Lefschetz fibration of the same genus $g \ge 1$, we can take $W_0$ to be simply connected.
If $b_2^+(W_0)  \equiv 3 \pmod{4}$, we are done and can take $W = W_0$.
Otherwise, $b_2^+(W_0)  \equiv 1 \pmod{4}$ and more work is needed.
Take a fiber sum of $W_0$ with $S^1 \times S^1 \times \Sigma_g$ along $\{\theta_0\}\times \{\theta_0\} \times \Sigma_g$ and a fiber of $W_0$ away from the embedding of $Z$ to get a new symplectic $4$-manifold $W_1$.

Let $\gamma,\gamma'\subset\Sigma_g$ be disjoint parallel
copies of a nonseparating simple closed curve. Consider
the two disjoint Lagrangian tori
\[
T_1=S^1\times\{\theta_1\}\times\gamma,\qquad
T_2=\{\theta_2\}\times S^1\times\gamma'
\]
in $W_1$ disjoint from $Z$. When $g$ is odd, take an
additional parallel copy $T_3$ of $T_1$.
The product of a common dual curve in each factor
gives a common dual torus for the $T_k$.
After orienting the $T_k$ appropriately, a small
perturbation of the symplectic form makes them
simultaneously symplectic by Gompf~\cite[Lemma~1.6]{Gompf95}.

Let $W$ be the fiber sum of $W_1$ with $r$ copies of
$E(1)$ along these tori, where $r=2$ for $g$ even
and $r=3$ for $g$ odd. Since $W_0$ is simply connected,
Mayer--Vietoris gives
$H_1(W_1;\mathbb Q)\cong H_1(T^2;\mathbb Q)$.
The sums along $T_1$ and $T_2$ kill the two generators,
respectively, since a regular fiber of $E(1)$ has
simply connected complement.
Thus $b_1(W)=0$, and the fiber sum formulas give
\[
b_2^+(W)=b_2^+(W_0)+2g-2+2r\equiv 3\pmod 4.
\]
\end{proof}

\begin{proposition}
Let $K$ be a knot in $S^3$ and $k < TB(K)$.
Then the trace $X_k(K)$ embeds in a closed, symplectic $4$-manifold $W$ with $b_1(W) = 0$ and $b^+_2(W) \equiv 3 \pmod{4}$ by a map that induces a nontrivial map
$H_2(X_k(K);\mathbb{Q})\to H_2(W;\mathbb{Q})$.
Equivalently, the mirror $\overline{K}$ is $(-k)$-slice in $W$ with a disk that is non-trivial in $H_2(W;\mathbb Q)$.
\label{proposition:stein_trace_emb}
\end{proposition}

\begin{proof}
Since $k < TB(K)$, the trace $X_k(K)$ is Stein and Lemma \ref{lemma:stein_embedding} gives such an embedding when $k \neq 0$.
When $k = 0$, the embedding may be trivial on second homology.
To fix this, attach a Stein $2$-handle to a Legendrian meridian of $X_0(K)$ to obtain a new Stein surface $J$.
The new Stein $2$-handle is attached with framing $-2$ and so there is a sphere $S \subset J$ with $[S]^2 = -2$.
Let $F \subset X_0(K)$ be a surface that generates $H_2(X_0(K);\mathbb Q)$ formed by capping off a Seifert surface for $K$.
The sphere $S$ intersects the surface $F$ in one point.
Now apply Lemma \ref{lemma:stein_embedding} to $J$ to get an embedding $X_0(K) \subset J \subset W$.
This embeds $X_0(K)$ in $W$ by a map non-trivial on second homology since $[F] \in H_2(X_0(K);\mathbb Q)$ pairs non-trivially with $[S] \in H_2(W;\mathbb Q)$.
Finally, the claim about sliceness follows immediately by the framed trace embedding lemma. 
\end{proof}

\begin{theorem}[{\cite[Theorem~2.8]{Yasui19}}]
Let $X$ be a closed $4$-manifold with $b_2^+(X) > 1$.
Suppose that there is a spin$^c$ structure $\mathfrak{s}$ with $BF_{X,\mathfrak{s}} \neq 0$.
Then, there exists no smoothly embedded sphere $\Sigma \subset X$ such that $[\Sigma]^2 \ge 0$ and $[ \Sigma  ] \neq 0$
in $H_2(X;\mathbb Q)$.
\label{theorem:BF_spheres}
\end{theorem}

\begin{theorem}
Let $X$ be a closed, BF-admissible symplectic $4$-manifold with $b_2^+(X)>b_1(X)$. If a knot $K \subset S^3$ is $k$-slice in $X$, then $k > TB(K)$.
\end{theorem}

Here BF-admissibility is understood in the sense of Ishida–Sasahira \cite{ISnonvanishing}. When \(b_1(X)=0\), the hypotheses reduce to \(b_2^+(X)\equiv 3\pmod 4\), giving Theorem \ref{thm:tb} in the introduction.

\begin{proof}
Suppose $K$ is $k$-slice in $X$ with a $k$-slice disk $D \subset X^\circ$ and $k < TB(K)$.
By Proposition \ref{proposition:stein_trace_emb}, the mirror $\overline{K}$ is $(-k)$-slice in a closed, symplectic $4$-manifold $W$ with $b_2^+(W) \equiv 3 \pmod{4}$ for $k < TB(K)$.
In particular, let $D' \subset W^\circ$ be a $(-k)$-slice disk that realizes the $(-k)$-sliceness of $\overline{K}$ in $W$.
The connected sum $X \# W = X^\circ \cup W^\circ$ then contains a sphere $\Sigma$ formed from the union of $D$ and $D'$. Since $b_1(W)=0$ and $b_2^+(W)\equiv 3\pmod 4$, Taubes's theorem~\cite{TaubesSW} implies that $W$ is BF-admissible.
Thus, by the nonvanishing theorem of Ishida and
Sasahira~\cite[Theorem~A]{ISnonvanishing},
the Bauer--Furuta invariant of $X\#W$ is nonzero.

The sphere $\Sigma$ is non-trivial in $H_2(X \# W; \mathbb Q)$ since $D'$ is non-trivial in $H_2(W^\circ;\mathbb Q)$ and has self intersection $[\Sigma]^2 = [D]^2 + [D']^2 = -k + k=0$.
This contradicts Theorem \ref{theorem:BF_spheres} and therefore $K$ is not $k$-slice in $X$ for $k < TB(K)$.

For the remaining $k = TB(K)$, if $K$ is $k$-slice in $X$, then the Whitehead double $Wh_k^+(K)$ is $0$-slice in $X$.
However, since $K$ has a Legendrian representative $\mathcal{K}$ with $tb(\mathcal{K}) = k$, its Legendrian Whitehead double has Thurston-Bennequin number $1$~\cite[\S5.1]{BST}.
This implies $TB(Wh_k^+(K)) \ge 1$ and we can apply the previous case to conclude that $Wh_k^+(K)$ is not $0$-slice in $X$.
We conclude that $K$ is not $k$-slice in $X$ when $k = TB(K)$ completing the proof.
\end{proof}

We supply three alternative proofs using different variations of adjunction inequalities for $b_1(X)=0$.

{
\renewcommand{\thetheorem}{\ref{thm:tb}}
\begin{theorem}\label{thm:tb0}
Let $X$ be a closed symplectic $4$-manifold with
$b_1(X)=0$ and $b_2^+(X)\equiv 3\pmod{4}$.
If a knot $K\subset S^3$ is $k$-slice in $X$, then
$k>TB(K)$.
\end{theorem}
\addtocounter{theorem}{-1}
}

\begin{proof}[First proof, using IKT]
Let $D\subset X^\circ$ be a $k$-slice disk for $K$.
Boundary-connect-sum $D$ with a genus-one surface
bounded by the right-handed trefoil $T=T(2,3)$ in
a small $4$-ball. The resulting surface
$\Sigma\subset X^\circ$ has boundary $K\#T$, genus one,
and self-intersection $[\Sigma]^2=-k$.

Since $TB(T)=1$, the Legendrian connected-sum formula
\cite{EH} gives
\[
TB(K\#T)=TB(K)+2.
\]
By Taubes's nonvanishing theorem, one can apply
\cite[Corollary~1.6]{IKT} to $\Sigma$, and obtain
\[
-k+\operatorname{TB}(K)+3
\le 2g(\Sigma)=2.
\]
Thus $k\ge\operatorname{TB}(K)+1$, as required.
\end{proof}

\begin{proof}[Second proof, using IMT]
Suppose $K$ is $k$-slice in $X$ with $k\le TB(K)$,
and let $D\subset X^\circ$ be a $k$-slice disk.
By stabilizing a maximal Legendrian representative
of $K$, we obtain a Legendrian knot $\Lambda$ with
$tb(\Lambda)=k$. The Legendrian Whitehead-double
construction \cite[\S5.1]{BST} shows that the positive
$k$-twisted Whitehead double $Wh_k^+(K)$ admits a
Legendrian representative with $tb=1$. Hence
\[
TB(Wh_k^+(K))\ge 1.
\]

On the other hand,
\cite[Lemma~2.10]{MMP} implies that $Wh_k^+(K)$
is $H$-slice in $X$. This contradicts
\cite[Corollary~1.7]{IMT}.
Therefore $k>TB(K)$.
\end{proof}

\begin{proof}[Third proof, using Baraglia]
Suppose $K$ is $k$-slice in $X$ with
$k\leq\operatorname{TB}(K)$, and let
$D\subset X^\circ$ be a $k$-slice disk.
By \cite{Rudolph1993,Rudolph1995}, the positive
$k$-twisted Whitehead double $\operatorname{Wh}_k^+(K)$
is strongly quasipositive, and hence has four-ball
genus one. On the other hand, \cite[Lemma 2.10]{MMP} implies
that $\operatorname{Wh}_k^+(K)$ is H-slice in $X$.
This contradicts Baraglia's relative genus bound
\cite[Theorem 1.2]{Baraglia}.
Therefore $k>\operatorname{TB}(K)$.
\end{proof}

{
\renewcommand{\thetheorem}{\ref{cor:exotik}}
\begin{corollary}
For each integer $k \in \Z$, there exists a pair of smooth, homeomorphic $4$-manifolds $X$ and $X'$ and a knot $K \subset S^3$ that is $k$-slice in $X$, but not in $X'$.
For example, one can take $X = 3 \CP \# 20 \barCP$, $X' = K3 \# \barCP$, and $K$ any knot with $TB(K) > k$. In particular, one may take $K=\#m\RHT$ for any
positive integer $m$ satisfying $2m-1>k$.
\end{corollary}
\addtocounter{theorem}{-1}
}
\begin{proof}
Let $X=3\CP \# 20\barCP, X'=K3\#\barCP$, and let $K$ be any knot in $S^3$. The double of the trace \(X_k(K)\) is \(S^2\times S^2\) for \(k\) even and \(\CP\#\barCP\) for \(k\) odd; in either case it is diffeomorphic to \(\CP\#2\barCP\) after a single blow-up. Hence,
\(-X_k(K)\) smoothly embeds in \((\CP\# 2\barCP)^\circ \subset X\). It follows from the framed trace embedding lemma that \(K\) is \(k\)-slice in \(X\).

It is proved in \cite{torisu,EH} that the maximal Thurston-Bennequin number satisfies
\[
TB(K_1\#K_2) = TB(K_1) + TB(K_2) + 1.
\]

Since $TB(\RHT) = 1$, it follows that \(TB(\#m\RHT)=2m-1\).
\end{proof}

The following theorem is an analogue of \cite[Theorem 1.10]{IMT}, where we consider $k$-slice knots instead of $H$-slice knots.

{
\renewcommand{\thetheorem}{\ref{thm:topk}}
\begin{theorem}
For each $k\in 2\Z$, there exists an infinite family of knots that are topologically $k$-slice but not smoothly $k$-slice in $K3$, and which are linearly independent in the concordance group.
\end{theorem}
\addtocounter{theorem}{-1}
}

\begin{proof}
First, let \( k \) be a positive even integer. For \( n > 1 \), define
\[
K_k(n) = \Wh{T_{2, 2^n - 1}} \kRHT .
\]
Since $K3$ is homeomorphic to $X \# S^2 \times S^2$, every knot is topologically $k$-slice in $K3$, as the double of the knot trace $X_k(K)$ is diffeomorphic to $S^2 \times S^2$. On the other hand, if $TB(K)>0$, we may stabilize a
Legendrian representative of $K$ to achieve
$tb=0$. The Legendrian Whitehead-double
construction then gives $TB(Wh_0^+(K))\geq 1$. Therefore,
\[
TB\bigl(K_k(n)\bigr)
= TB\bigl(\Wh{T_{2,2^n-1}}\bigr) + 2k
> 2k,
\]
and Theorem~\ref{thm:tb} implies that $K_k(n)$ is not smoothly $k$-slice in $K3$. 

Since the signature of an untwisted Whitehead double is zero while $\sigma(\mRHT) = -2m$, it follows that for $m \neq 0$
\[
\mRHT \notin \mathrm{Span}_{\Z}\{\Wh{T_{2,2^n-1}}\}.
\]
Moreover, Hedden and Kirk proved in \cite{HK} that the family \(\{\Wh{T_{2,2^n-1}}\}_{n\ge 2}\) is linearly independent in the knot concordance group. Consequently, we conclude that the knots $K_k(n)$ are linearly independent for each fixed $k$.

For $k \le 0$, consider the family $\{\Wh{T_{2, 2^n - 1}}\}$. As above, they are all topologically but not smoothly $k$-slice in $K3$, and they are linearly independent in the concordance group.
\end{proof}

\begin{remark}
In \cite{MM}, Marengon and Mihajlovi\'c showed that all knots with unknotting number at most $21$ are smoothly slice in $K3$. For $k\le 20$, the unknotting number of $K_k(n)$ is at most $21$, and thus these knots are all smoothly slice. However, we do not know whether they would be smoothly slice for $k>20$. In Section \ref{sec:kslice}, we build more knots which are smoothly slice but not $k$-slice for large $k$.
\end{remark}

\section{Slice vs.\ $k$-slice} \label{sec:kslice}

In this section, we study the relationship between sliceness and
$k$-sliceness in $K3$. We construct smoothly $k$-slice knots for
every even integer $k$, and show that for every integer $k$,
there exists a knot that is smoothly slice but not smoothly
$k$-slice in K3.

We begin with a simple geometric construction that we call
\emph{knitting}. The idea is to build new slice disks from
existing ones by attaching bands along their boundaries.
The advantage of this construction is that the homology class
of the resulting disk can be read off directly from those of
the original disks.

\begin{definition}[Knitted surface]\label{def:knitted-surface}
Let $F_1,\ldots,F_m\subset X^\circ$ be disjoint properly
embedded oriented surfaces with nonempty boundary.
A surface obtained from $F_1\sqcup\cdots\sqcup F_m$
by attaching disjoint, orientation-compatible bands along
their boundaries is called a \emph{knitted surface}.
We call the $F_i$ its \emph{sheets}.
A knitted surface that is a disk is called a
\emph{knitted slice disk}.
\end{definition}

\begin{remark}[Kirby Bookkeeping]
A knitted slice disk is obtained from disjoint slice disks
by attaching a tree of disjoint, orientation-compatible bands.
The knitted disk represents the sum of the classes of its
sheets. Knitting can also provide an alternative construction
of knots and slicing framings obtained by repeated handle slides.
\end{remark}

A useful instance of knitting arises when
the sheets are parallel copies of a single slice disk.
In this case, the slicing coefficient of the knitted disk
can be determined directly from that of the original disk.
\begin{figure}[h]
{
   \fontsize{10pt}{11pt}\selectfont
   \def\svgwidth{3.8in}
   \begin{center}
\begingroup%
  \makeatletter%
  \providecommand\color[2][]{%
    \errmessage{(Inkscape) Color is used for the text in Inkscape, but the package 'color.sty' is not loaded}%
    \renewcommand\color[2][]{}%
  }%
  \providecommand\transparent[1]{%
    \errmessage{(Inkscape) Transparency is used (non-zero) for the text in Inkscape, but the package 'transparent.sty' is not loaded}%
    \renewcommand\transparent[1]{}%
  }%
  \providecommand\rotatebox[2]{#2}%
  \newcommand*\fsize{\dimexpr\f@size pt\relax}%
  \newcommand*\lineheight[1]{\fontsize{\fsize}{#1\fsize}\selectfont}%
  \ifx\svgwidth\undefined%
    \setlength{\unitlength}{904.29138184bp}%
    \ifx\svgscale\undefined%
      \relax%
    \else%
      \setlength{\unitlength}{\unitlength * \real{\svgscale}}%
    \fi%
  \else%
    \setlength{\unitlength}{\svgwidth}%
  \fi%
  \global\let\svgwidth\undefined%
  \global\let\svgscale\undefined%
  \makeatother%
  \begin{picture}(1,0.4140151)%
    \lineheight{1}%
    \setlength\tabcolsep{0pt}%
    \put(0,0){\includegraphics[width=\unitlength,page=1]{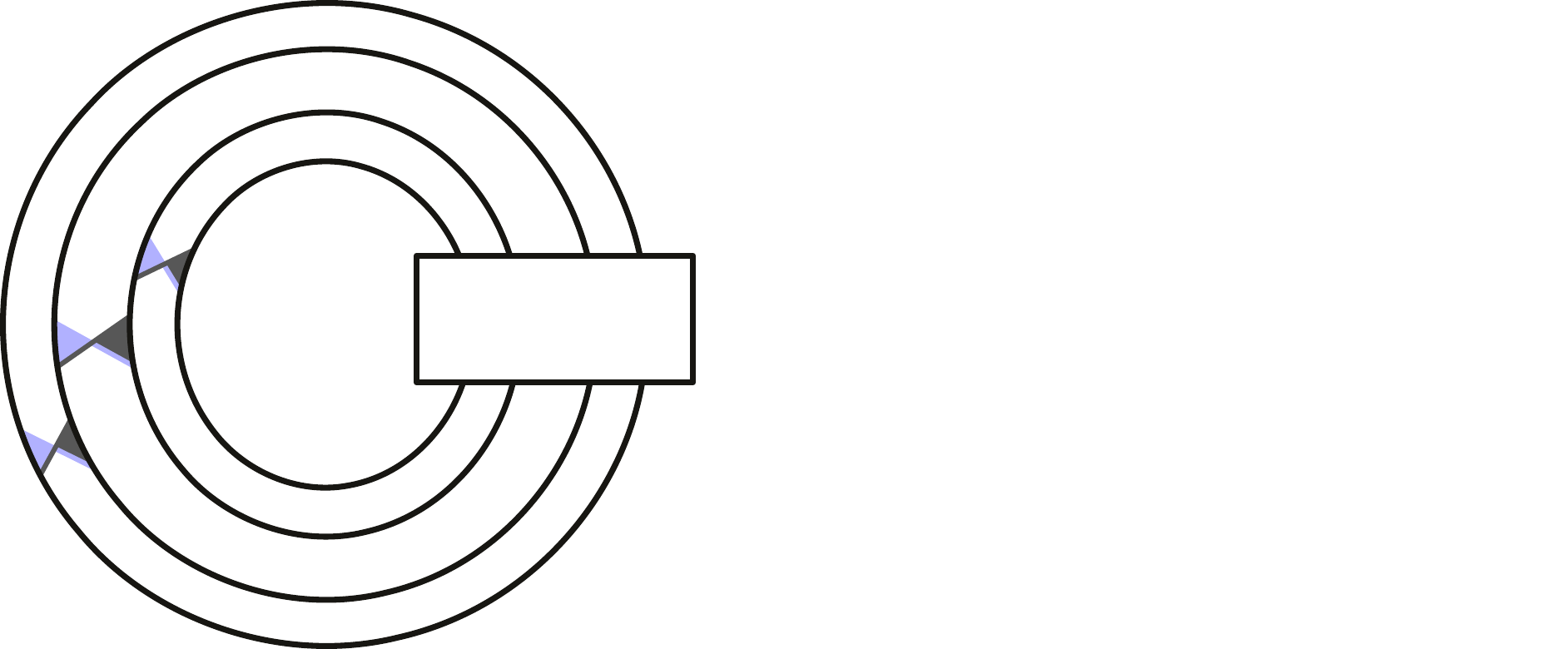}}%
    \put(0.32823944,0.20124439){\color[rgb]{0,0,0}\makebox(0,0)[lt]{\lineheight{1.25}\smash{\begin{tabular}[t]{l}\textbf{$+2$}\end{tabular}}}}%
    \put(0.04588231,0.16242435){\color[rgb]{0,0,0}\makebox(0,0)[lt]{\lineheight{1.25}\smash{\begin{tabular}[t]{l}\textbf{...}\end{tabular}}}}%
    \put(0.32763703,0.14566816){\color[rgb]{0,0,0}\makebox(0,0)[lt]{\lineheight{1.25}\smash{\begin{tabular}[t]{l}\textbf{...}\end{tabular}}}}%
    \put(0.60200587,0.16242435){\color[rgb]{0,0,0}\makebox(0,0)[lt]{\lineheight{1.25}\smash{\begin{tabular}[t]{l}\textbf{...}\end{tabular}}}}%
    \put(0,0){\includegraphics[width=\unitlength,page=2]{torus_band.pdf}}%
    \put(0.88417568,0.20124436){\color[rgb]{0,0,0}\makebox(0,0)[lt]{\lineheight{1.25}\smash{\begin{tabular}[t]{l}\textbf{$+2$}\end{tabular}}}}%
    \put(0.8830131,0.14566867){\color[rgb]{0,0,0}\makebox(0,0)[lt]{\lineheight{1.25}\smash{\begin{tabular}[t]{l}\textbf{...}\end{tabular}}}}%
  \end{picture}%
\endgroup%

   \end{center}
   \caption{}
   \label{fig:bands}
}
\end{figure}

\begin{proposition}[Knitting parallel disks]
\label{prop:knitting-parallel}
Suppose that a knot $K$ is smoothly $k$-slice in $X$.
For any $n\ge 1$, every oriented band sum of $n$
coherently oriented parallel copies of $K$, taken
with the framing induced by a $k$-slice disk, is
smoothly $(n^2k)$-slice in $X$.
\end{proposition}

\begin{proof}
Let $D$ be a $k$-slice disk for $K$. Knit $n$ parallel
copies of $D$ using the bands of the given band sum.
The resulting disk $D'$ represents $n[D]$, so
$[D']^2=n^2[D]^2=-n^2k.$
\end{proof}

\begin{remark}
If $p$ copies are oriented as $K$ and $q$ oppositely,
the knitted disk represents $(p-q)[D]$ and hence
has slicing coefficient $(p-q)^2k$.
\end{remark}

\begin{corollary}\label{prop:torus}
For every $n\ge1$, the torus knots $T(n,2n\pm1)$
are smoothly $2n^2$-slice in K3.
\end{corollary}

\begin{proof}
Let $S$ be an embedded sphere in $K3$ with
self-intersection $-2$. Removing a small ball
meeting $S$ in a disk gives a $2$-slice disk $D$
for the unknot. Since the induced framing on the boundary is $2$, the boundaries of $n$ parallel copies of $D$
form the torus link $T(n,2n)$. Attaching the
bands shown in Figure~1 gives $T(n,2n\pm1)$,
according to the choice of half-twists.
The result follows from
Proposition~\ref{prop:knitting-parallel}.
\end{proof}

{
\renewcommand{\thetheorem}{\ref{thm:slicenotk}}
\begin{theorem}
For each integer $k\in \mathbb{Z}$, there exists a knot that is slice but not $k$-slice in $K3$.
\end{theorem}
\addtocounter{theorem}{-1}
}

\begin{proof}
The maximal Thurston-Bennequin number of the torus knot $T(p,q)$ is $pq-p-q$ for $p,q$ positive. In particular, it follows from Theorem \ref{thm:tb} that the torus knot $T(n,2n+1)$ is not $k$-slice for $$k<TB(T(n,2n+1)) = 2n^2 -2n -1.$$ On the other hand, Corollary~\ref{prop:torus} shows that \( T(n, 2n+1) \) is \( 2n^2 \)-slice and hence slice in \( K3 \).
\end{proof}

Notice that there are nine disjoint spheres in $K3$ with self-intersection $-2$. Thus, we can use four disjoint spheres $S_i$ in $K3$ to build $k$-slice knots for each positive even integer $k$. We denote the corresponding punctured $S_i$ by $D_i$. By Lagrange's four-square theorem, we may write
$k=2(n_1^2+n_2^2+n_3^2+n_4^2)$ for some nonnegative
integers $n_i$. We knit multiple sheets together and obtain a knitted slice disk with homology class $\sum_{i=1}^4 n_i[D_i]$, whose self-intersection number is $(-2)\cdot (n_1^2 + n_2^2 + n_3^2 + n_4^2) = -k$. Thus, we have the following:

\begin{proposition}
 For each positive even integer $k$, there exists a knot that is $k$-slice in $K3$. 
\end{proposition}

The existence of disjoint embedded spheres of self-intersection
$-2$ in $K3$ allows us to readily construct slice disks of
negative self-intersection. To realize disks of positive
self-intersection, we take a different approach and focus on the nucleus constructed in \cite{nuclei}, which consists of a $0$-framed $2$-handle attached along the right-handed trefoil and a $(-2)$-framed $2$-handle attached along the meridian of the trefoil (see \cite[Figure~8.14]{GS}). By the framed trace embedding lemma \cite[Lemma 3.3]{19trace}, a knot $K$ is $n$-slice in $X$ if and only if $-X_n(K)$ smoothly embeds in $X$. We perform Kirby calculus to get $n$-traces embedded in the nucleus for each even $n$ as follows. 

{
\renewcommand{\thetheorem}{\ref{thm:cable}}
\begin{theorem}
For each even integer $k \in 2\Z$, there exists a knot that is $k$-slice in $K3$. More precisely, for every integer $n\ne 0$, the mirror
of the $(n,1)$-cable of the right-handed trefoil is
smoothly $(2-2n)$-slice in K3. For $n=0$, the unknot
is smoothly $2$-slice in K3.
\end{theorem}
\addtocounter{theorem}{-1}
}

\begin{proof}
We first prove the case for $n \ge 1$. Isotope the meridian to the trivial torus knot $T(n+1,-1)$, and slide over the zero-framed trefoil along the indicated arrow. The resulting knot $K(n)$ is isotopic to the $(n,1)$-cable of the right-handed trefoil (see Figure \ref{fig:cabbage}). 
\begin{figure}[h]
{
   \fontsize{10pt}{11pt}\selectfont
   \def\svgwidth{5.7in}
   \begin{center}
   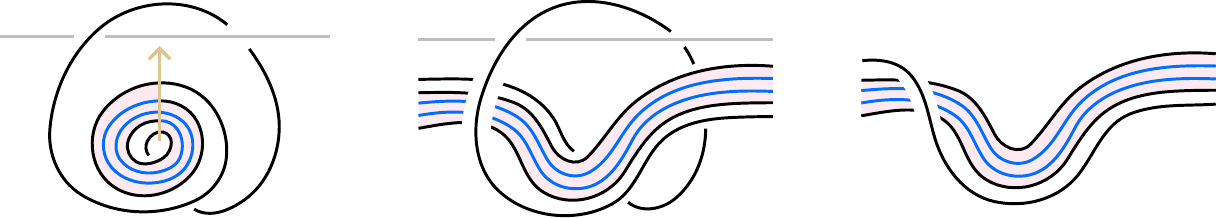
   \end{center}
   \caption{}
   \label{fig:cabbage}
}
\end{figure}

Since the linking number between the trefoil and the meridian is one (under the orientations compatible with the handleslides we just performed), the framing of $K(n)$ is 
\begin{equation}
\label{eq:link}
(n,\,1)
\begin{pmatrix}
0 & 1 \\
1 & -2
\end{pmatrix}
\begin{pmatrix}
n \\
1
\end{pmatrix}
= 2n - 2.
\end{equation}
Thus $X_{2n-2}(K(n))$ is a submanifold of the nucleus in $K3$. By the framed trace embedding lemma, we conclude that $-K(n)$ is $(2-2n)$-slice in $K3$. 

For $n\le -1$, we reverse all the crossings shown in Figure \ref{fig:cabbage} (without changing the zero-framed right-handed trefoil). Now, since the linking number is $-1$, the framing of the resulting knot is $2n-2$. Thus, we have that the mirror of the $(n,1)$-cable of right-handed trefoil is $(2-2n)$-slice in $K3$ for all $n \neq 0$.

Finally, when $n=0$, no handle slides are needed.
The $(-2)$-framed meridian is the unknot, so the unknot is $2$-slice in K3.

\end{proof}
\begin{figure}[h]
{
   \fontsize{10pt}{11pt}\selectfont
   \def\svgwidth{3.3in}
   \begin{center}
   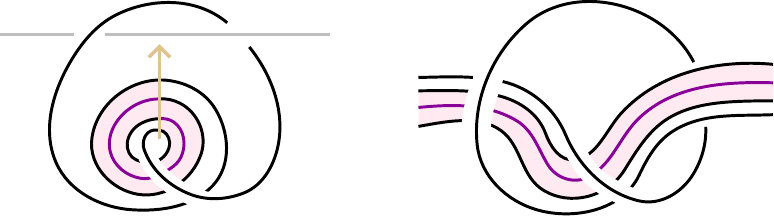
   \end{center}
   \caption{}
   \label{fig:pattern}
}
\end{figure}

\begin{proposition}\label{prop:elliptic-framings}
Let $r\ge 1$ be an integer. For every $k\in\mathbb Z$, there exists
 a knot that is smoothly $k$-slice in $E(r)$ if and only if
$r$ is odd or $k$ is even.
\end{proposition}

\begin{proof}
The handle slides of Theorem~\ref{thm:cable} in $N(s)$
give $(2m-s)$-framed traces for all $m\in\mathbb Z$,
with $m=0$ giving the unknot. Thus every manifold
containing $N(s)$ admits smoothly $(s-2m)$-slice knots.

For $r\ge2$, $E(r)$ contains $N(r)$ and $N(2)$
\cite[Section~3.1 and Exercise~3.1.12(c)]{GS}.
These realize all integers when $r$ is odd and all
even integers when $r$ is even. Since $E(r)$ has
even intersection form for even $r$, the latter
are the only possible framings.

For $r=1$, the doubles of both even- and odd-framed
knot traces occur as connected summands in $E(1)\cong\mathbb{CP}^2\#9\overline{\mathbb{CP}}^{\,2}
\cong(S^2\times S^2)\#8\overline{\mathbb{CP}}^{\,2}$. The framed trace
embedding lemma implies that every knot is
smoothly $k$-slice in $E(1)$ for every $k\in\mathbb Z$.
\end{proof}

There is considerable freedom in how we slide the meridian
within the nucleus. For $n\ge 1$, let $P_n$ denote the
pattern shown in Figure~\ref{fig:pattern} (right), and let
$P_{-n}$ denote its mirror.

\begin{proposition}
The mirror of $P_n(T(2,3))$ is $(2-2n)$-slice in $K3$ for $n\neq 0$.
\end{proposition} 

As shown in Examples 2.5 and 3.3 of \cite{MMP}, the left-handed trefoil is $0$-slice but not $H$-slice in $K3$. We produce more examples by handle slides inside the nucleus used above.

\begin{proposition}
For any framed knot $(K,n)$, the knot $\Whn{K} \# \LHT$ is $0$-slice in $K3$, and the knot $\Wha{K} \# \LHT$ is $4$-slice in $K3$.
\end{proposition}

\begin{figure}[h]
{
   \fontsize{10pt}{11pt}\selectfont
   \def\svgwidth{6in}
   \begin{center}
\begingroup%
  \makeatletter%
  \providecommand\color[2][]{%
    \errmessage{(Inkscape) Color is used for the text in Inkscape, but the package 'color.sty' is not loaded}%
    \renewcommand\color[2][]{}%
  }%
  \providecommand\transparent[1]{%
    \errmessage{(Inkscape) Transparency is used (non-zero) for the text in Inkscape, but the package 'transparent.sty' is not loaded}%
    \renewcommand\transparent[1]{}%
  }%
  \providecommand\rotatebox[2]{#2}%
  \newcommand*\fsize{\dimexpr\f@size pt\relax}%
  \newcommand*\lineheight[1]{\fontsize{\fsize}{#1\fsize}\selectfont}%
  \ifx\svgwidth\undefined%
    \setlength{\unitlength}{606.9998193bp}%
    \ifx\svgscale\undefined%
      \relax%
    \else%
      \setlength{\unitlength}{\unitlength * \real{\svgscale}}%
    \fi%
  \else%
    \setlength{\unitlength}{\svgwidth}%
  \fi%
  \global\let\svgwidth\undefined%
  \global\let\svgscale\undefined%
  \makeatother%
  \begin{picture}(1,0.17228092)%
    \lineheight{1}%
    \setlength\tabcolsep{0pt}%
    \put(0,0){\includegraphics[width=\unitlength,page=1]{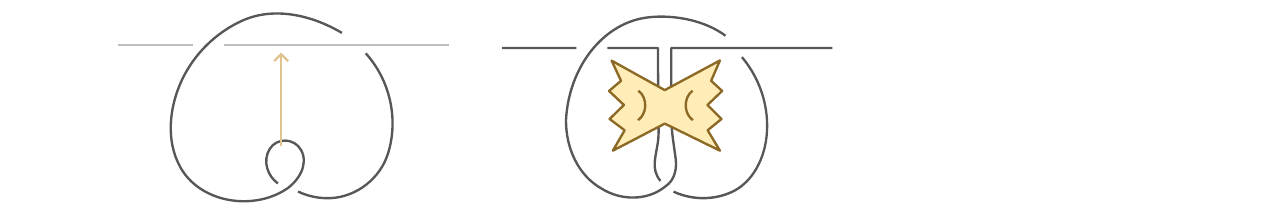}}%
    \put(0.51834346,0.08564082){\color[rgb]{0,0,0}\makebox(0,0)[lt]{\lineheight{1.25}\smash{\begin{tabular}[t]{l}\textbf{$\varphi$}\end{tabular}}}}%
    \put(0,0){\includegraphics[width=\unitlength,page=2]{farfalle.pdf}}%
    \put(0.81224778,0.08514197){\color[rgb]{0,0,0}\makebox(0,0)[lt]{\lineheight{1.25}\smash{\begin{tabular}[t]{l}\textbf{$\varphi$}\end{tabular}}}}%
    \put(0,0){\includegraphics[width=\unitlength,page=3]{farfalle.pdf}}%
    \put(0.21498331,0.08789899){\color[rgb]{0,0,0}\makebox(0,0)[lt]{\lineheight{1.25}\smash{\begin{tabular}[t]{l}\textbf{$\varphi$}\end{tabular}}}}%
  \end{picture}%
\endgroup%

   \end{center}
   \caption{}
   \label{fig:farfalle}
}
\end{figure}

\begin{proof}
Let $\varphi$ be a band whose trivial closure is the framed knot $(K,n)$. We represent $\varphi$ by a \emph{farfalle}, with the understanding that the band is contained in the farfalle (see Figure~\ref{fig:farfalle}). We slide the $(-2)$-framed meridian in the nucleus along $\varphi$, as shown in the first frame of Figure~\ref{fig:farfalle}. The resulting knot in the second frame is isotopic to that in the third frame, which is the connected sum of the $n$-twisted positive Whitehead double along $K$ with $\RHT$. 

Using the linking form as in~\eqref{eq:link}, we see that the framing of the resulting knot after the handleslide is zero. Taking the mirror to correct for outward normal first orientation,
and relabeling $(\overline K,-n)$ as $(K,n)$, we conclude that $Wh^-_n(K)\#LHT$ is smoothly $0$-slice in $K3$.
Similarly, by reversing all the crossings in Figure \ref{fig:farfalle} without changing the zero-framed right-handed trefoil, we conclude that $\Wha{K} \# \LHT$ is smoothly $4$-slice in $K3$.
\end{proof}

\begin{corollary}\label{cor:0H}
There exists an infinite family of knots that are smoothly $0$-slice but not topologically $H$-slice in $K3$, and which are linearly independent in the concordance group. Moreover, the mirrors of these knots are not smoothly $0$-slice.
\end{corollary}

\begin{proof}
Let $K(n)=\Who{T_{-2,\,2^n-1}} \# \LHT$ for $n\ge 2$. Since the Arf invariant vanishes for untwisted Whitehead doubles and equals one for trefoils, we have $\Arf\bigl(K(n)\bigr)\equiv 1 \pmod{2}$. It follows from~\cite[Theorem~3.2]{MMP} that $K(n)$ is not topologically $H$-slice in $K3$.

The mirror of $K(n)$ is
\[
K_1(n)=\Wh{T_{2,\,2^n-1}} \# \RHT.
\]
By the same argument as in the proof of Theorem~\ref{thm:topk}, the knots $K_1(n)$ are not smoothly $0$-slice and are linearly independent.
\end{proof}

In the same spirit, we can also find infinitely many $k$-slice knots which are linearly independent in the smooth concordance group. For instance, we could add full twists to the last handleslide band in Figure \ref{fig:cabbage}.

{
\renewcommand{\thetheorem}{\ref{thm:manyk}}
\begin{theorem}
For each even integer $k\in 2\Z$, there exists an infinite
family of smoothly $k$-slice knots in $K3$ that is linearly
independent in the smooth concordance group.
\end{theorem}
\addtocounter{theorem}{-1}
}

\begin{figure}[h]
{
   \fontsize{10pt}{11pt}\selectfont
   \def\svgwidth{5.5in}
   \begin{center}
\begingroup%
  \makeatletter%
  \providecommand\color[2][]{%
    \errmessage{(Inkscape) Color is used for the text in Inkscape, but the package 'color.sty' is not loaded}%
    \renewcommand\color[2][]{}%
  }%
  \providecommand\transparent[1]{%
    \errmessage{(Inkscape) Transparency is used (non-zero) for the text in Inkscape, but the package 'transparent.sty' is not loaded}%
    \renewcommand\transparent[1]{}%
  }%
  \providecommand\rotatebox[2]{#2}%
  \newcommand*\fsize{\dimexpr\f@size pt\relax}%
  \newcommand*\lineheight[1]{\fontsize{\fsize}{#1\fsize}\selectfont}%
  \ifx\svgwidth\undefined%
    \setlength{\unitlength}{578.29626369bp}%
    \ifx\svgscale\undefined%
      \relax%
    \else%
      \setlength{\unitlength}{\unitlength * \real{\svgscale}}%
    \fi%
  \else%
    \setlength{\unitlength}{\svgwidth}%
  \fi%
  \global\let\svgwidth\undefined%
  \global\let\svgscale\undefined%
  \makeatother%
  \begin{picture}(1,0.18025172)%
    \lineheight{1}%
    \setlength\tabcolsep{0pt}%
    \put(0,0){\includegraphics[width=\unitlength,page=1]{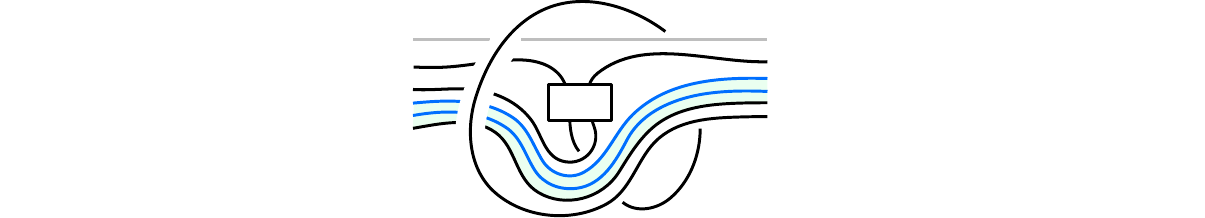}}%
    \put(0.47107329,0.09109518){\color[rgb]{0,0,0}\makebox(0,0)[lt]{\lineheight{1.25}\smash{\begin{tabular}[t]{l}\textbf{$m$}\end{tabular}}}}%
    \put(0,0){\includegraphics[width=\unitlength,page=2]{twisted_white.pdf}}%
    \put(0.84893784,0.0977425){\color[rgb]{0,0,0}\makebox(0,0)[lt]{\lineheight{1.25}\smash{\begin{tabular}[t]{l}\textbf{$m$}\end{tabular}}}}%
    \put(0,0){\includegraphics[width=\unitlength,page=3]{twisted_white.pdf}}%
  \end{picture}%
\endgroup%

   \end{center}
   \caption{}
   \label{fig:twisted_wh}
}
\end{figure}

\begin{proof}
Fix $n\geq 1$. We slide the meridian as indicated by the arrow,
with the final slide done with $m$ full twists. After isotopy,
the resulting knot is a satellite of the right-handed trefoil
with pattern as shown in the third frame of Figure~\ref{fig:twisted_wh}.
The resulting knot has framing $2n-2$, and hence the framed
trace embedding lemma implies that the mirror of
\[
K_{n,m}:=P_{n,m}(\mathrm{RHT})
\]
is $(2-2n)$-slice in $K3$.

Since $P_{n,m}(U)$ is isotopic to the twist knot with $m$
full twists, the Alexander polynomial of $K_{n,m}$ is
\[
\Delta_{K_{n,m}}(t)
=\bigl(-mt^{-1}+(2m+1)-mt\bigr)
\Delta_{\mathrm{RHT}}(t^n).
\]
For $m\leq -2$, let $\omega_m$ be the root in the upper
half-plane of $\Delta_{P_{n,m}(U)}(t)$. Since
\[
\omega_m+\omega_m^{-1}=2+\frac{1}{m}\in(1,2),
\]
we have that $\omega_m$ lies on the unit circle and
$\omega_m\ne\omega_{m'}$ whenever $m\ne m'$.
Moreover, $\omega_m$ is not a root of unity, since
$2+1/m$ is rational but not an integer. Since all roots of $\Delta_{\mathrm{RHT}}(t^n)$ are roots
of unity, $\omega_m$ is a simple root of
$\Delta_{K_{n,m}}$ and is not a root of
$\Delta_{K_{n,m'}}$ for $m'\ne m$.
By \cite[Theorem 2.4]{GL}, the
Levine--Tristram signature of $K_{n,m}$ has a nonzero
jump at $\omega_m$, while those of the other knots
are continuous there. Thus, the knots $K_{n,m}$,
and hence their mirrors, are linearly independent.

For $n=0$, slide the meridian twice in opposite
directions, introducing $m$ full twists in the last
band. Denote the resulting pattern by $P_{0,m}$. Then
$P_{0,m}(U)$ is again the twist knot with $m$ full twists. For $n\leq -1$, we reverse all the crossings shown
in Figure~\ref{fig:twisted_wh} (without changing the zero-framed
right-handed trefoil). Since the Alexander polynomial is invariant under
taking mirrors, the same argument applies. 
\end{proof}

\begin{remark}
Pairwise nonconcordance also follows from the Fox--Milnor
condition \cite{FoxMilnor}. Indeed, for $m\leq -2$, the
symmetric polynomial $-mt^{-1}+(2m+1)-mt$ is irreducible,
since its quadratic has discriminant $4m+1<0$.
For distinct $m,m'\leq -2$, this factor appears with odd
multiplicity in the Alexander polynomial of
$K_{n,m}\#(-K_{n,m'})$, contradicting the
Fox--Milnor condition.
\end{remark}

So far, we have constructed infinitely many knots realizing
a prescribed slicing coefficient. We now turn to the converse
question of which slicing coefficients can be realized by
a fixed knot.

\begin{definition}
Let $K\subset S^3$ be a knot and $X$ a closed
$4$-manifold. The \emph{slicing spectrum} of $K$
with respect to $X$ is
\[
\mathcal F_X(K)
=\{k\in\mathbb Z\mid K\text{ is smoothly }k\text{-slice in }X\}.
\]
\end{definition}

Notice that for every $n\neq 0$, the knot $A_n := \overline{(\mathrm{RHT})_{n,1}}$ in Theorem \ref{thm:cable} is also smoothly $0$-slice in $K3$.
Indeed, the left-handed trefoil is smoothly $0$-slice in $K3$. Knitting $|n|$ parallel copies of its slice disk with $|n|-1$ standard cabling bands gives a (knitted)
$0$-slice disk for
\[
(\mathrm{LHT})_{n,-1}
=\overline{(\mathrm{RHT})_{n,1}}.
\]

\begin{proposition}\label{prop:several-framings}
For any two disjoint bands $b,b'$ joining the
components of the split link
$A_2\sqcup A_3\sqcup A_5$, the band sum $A_2\#_b A_3\#_{b'} A_5$ is smoothly
$k$-slice in $K3$ for
\[
k\in\{-14,-12,-10,-8,-6,-4,-2,0\}.
\]
In particular, this holds for $A_2\#A_3\#A_5$.
\end{proposition}

\begin{proof}
We use the fact that $K3$ contains three disjoint copies of $N(2)$.
Since each $A_n$ is smoothly $(2-2n)$-slice and
$0$-slice in $N(2)$, taking boundary connected sums
of the disks along the fixed bands gives all eight
slicing coefficients
\[
\{0,-2\}+\{0,-4\}+\{0,-8\}
=\{-14,-12,\ldots,0\}.
\]
\end{proof}

The examples above show that a knot can admit several slicing framings.
For the cables of Theorem~\ref{thm:cable} with $n\geq 1$, the adjunction inequality
shows that the constructed framings are minimal and also determines
their four-ball genera.

\begin{proposition}\label{prop:minimum-framing}
For $p\ge1$, let $A_p=\overline{(\mathrm{RHT})_{p,1}}$.
Then $g_4(A_p)=p$, and
\[
\min\mathcal F_{E(r)}(A_p)=2-2p
\qquad\text{for every }r\ge2.
\]
\end{proposition}

\begin{proof}
By Theorem~\ref{thm:cable}, $A_p$ is smoothly
$(2-2p)$-slice in $N(2)$, hence in every $E(r)$
with $r\ge2$ \cite[Exercise~3.1.12(c)]{GS}.
Capping the disk with a genus-$g$ surface
in $B^4$ gives a closed surface of self-intersection
$2p-2$. 
By the adjunction inequality in
\cite[Theorem 4.1]{MMP} with the genus-zero case excluded by
\cite[Theorem~4.3]{MMP}, we conclude that $g_4(A_p)\ge p$. 

Since $A_p$ has a genus-$p$
Seifert surface, we obtain $g_4(A_p)=p$.
Moreover, any slicing coefficient $k<2-2p$ would
give, after capping with a genus-$p$ Seifert surface,
a closed surface of self-intersection $-k>2p-2$,
contradicting the same adjunction inequality.
\end{proof}

We now knit parallel copies of the disk for $A_p$. With the standard
cabling bands, adjunction again determines the four-ball genus.

\begin{proposition}\label{prop:elliptic-knitted-genus}
Let $r\ge2$, $n\ge2$, and $2p>r$. Then the
$(n,1+n(r-2p))$-cable $L$ of $A_p$ satisfies
\[
g_4(L)=g_3(L).
\]
Moreover, when $r=2$, the constructed disk realizes
$\min\mathcal F_{E(s)}(L)$ for every $s\ge2$.
\end{proposition}

\begin{proof}
The handle slides of Theorem~\ref{thm:cable} give an
$(r-2p)$-slice disk for $A_p$ in $N(r)\subset E(r)$.
Knitting $n$ parallel copies with the standard cabling
bands gives an $n^2(r-2p)$-slice disk for $L$.
Since the canonical class of $E(r)$ pairs with the
original disk with absolute value $r-2$, adjunction
and Schubert's cabling formula \cite{Schubert} give
\[
2g_4(L)-2\ge n^2(2p-r)+n(r-2)=2g_3(L)-2.
\]
When $r=2$, the knitted disk is also contained in every
$E(s)$ with $s\ge2$. Its slicing coefficient is minimal
by the same adjunction argument as in
Proposition~\ref{prop:minimum-framing}.
\end{proof}

\begin{remark}
These four-ball genera can also be obtained from the $\tau$-invariant using
Hom's cabling formulas in \cite[Theorems 1 and 2]{Hom}.
Here, we simply observe that capping the disks constructed by Kirby calculus
gives the same values through the adjunction inequality.
\end{remark}
\section{knots vs. links}\label{sec:links}

In this section, we discuss sliceness of links. Norman and Suzuki showed that every knot is smoothly slice in $S^2\times S^2$ \cite{No69,Su69}. (This also follows by doubling the zero-trace of a knot and applying the trace embedding lemma.) However, links behave quite differently. Miyazaki and Yasuhara constructed a two-component link that is not even topologically slice in $S^2\times S^2$ \cite{MY97}. More recently, Marengon and McDonald combined smooth genus bounds with classical knot invariants to construct smoothly nonslice two-component links in $\mathbb{CP}^2\#\overline{\mathbb{CP}}^2$ and $S^2\times S^2$ \cite{MM24,MM26}. The topological sliceness of their examples remains open.

Miyazaki and Yasuhara's construction uses a spatial theta graph whose constituent knots are all figure-eight knots, so that a certain band sum of the two components is again a figure-eight knot; see \cite[Figure~2]{MM24}. If the link were slice, the mod-two intersection form would force one of these knots to bound a characteristic disk, which is ruled out by topological obstructions.

Our construction in $K3$ builds on their isotropic argument, but detects a different phenomenon. While their characteristic-class obstruction rules out topological sliceness, some of our split links are already topologically slice in $S^4$, yet are not smoothly slice in $K3$. Our Thurston--Bennequin obstruction to $k$-sliceness constrains the self-intersections of hypothetical slice disks, leading to a contradiction with the Viro--Gilmer inequality and the Arf-invariant obstruction \cite{MMP}.

Yasuhara's obstruction \cite{Y96} shows that the split union of twelve Hopf links cannot bound disjoint orientable surfaces in punctured $K3$, since its mod-two linking matrix has rank $24>b_2(K3)=22$. This obstruction vanishes for completely split links. By combining the intersection form with the Thurston--Bennequin bound, we obtain nonslice links with fewer components, even when the links are completely split. In particular, twenty right-handed trefoils suffice in $K3$. 

\begin{theorem}\label{thm:b2-}
Let $X$ be a closed, symplectic $4$-manifold with $b_1(X) = 0$ and $b_2^+(X) \equiv 3 \pmod{4}$. There exist $(b_2^-(X) + 1)$-component links that are not slice in $X$. For example, one can take $L$ to be the disjoint union of $(b_2^-(X) + 1)$-many right-handed trefoils.
\end{theorem}

\begin{proof}
Let $L$ be a split link with $(b_2^-(X)+1)$ components, each having positive $TB$-number. Suppose that $L$ is slice in $X$, and let $D_i$ denote a slice disk for the $i$-th component $K_i$. By Theorem~\ref{thm:tb}, since $TB(K_i) > 0$, the knot $K_i$ is not $k$-slice for any $k \le 0$. It follows that $[D_i]^2 < 0$ for each $i$. 

Moreover, since $L$ splits, we have $[D_i] \cdot [D_j] = 0$ for $i \ne j$. Thus, the classes $[D_i]$ span a negative-definite subspace of $H_2(X^\circ, \partial X^\circ; \mathbb Q)$ of rank $(b_2^-(X)+1)$, which contradicts the definition of $b_2^-(X)$. 
\end{proof}
{
\renewcommand{\thetheorem}{\ref{cor:20}}
\begin{corollary}
There is a $20$-component link that is not slice in $K3$.
\end{corollary}
\addtocounter{theorem}{-1}
}

\begin{proof}
Let $L$ be the disjoint union of 20 right-handed trefoils. Since $TB(\RHT) = 1$, apply Theorem~\ref{thm:b2-} to the $K3$ surface, where $b_2^+ = 3$ and $b_2^- = 19$.
\end{proof}

\begin{remark}
Every oriented band sum $K$ of the twenty right-handed
trefoils in the preceding corollary is smoothly slice
in K3. Indeed, changing one crossing in each trefoil
turns $K$ into a ribbon knot. Thus $c_4(K)\le 20$,
and the claim follows from \cite[Corollary 1.3]{MM}. However, no slice disk for $K$ can be obtained by
knitting disjoint slice disks for the original
twenty components, since the link itself is not
smoothly slice in K3.
\end{remark}

We can reduce the number of components from $20$ to $12$
by considering the divisibility of the disk classes.

\begin{proposition}\label{prop:mixed-twelve}
Let $L=K_1\sqcup\cdots\sqcup K_{12}$ be a split link.
Suppose that, for each $i$, at least one of the following holds:
\begin{itemize}
\item $\sigma(K_i)-g_4(K_i)\geq 38$;
\item $\sigma(K_i)=0$ and $\operatorname{TB}(K_i)\geq 77$;
\item $\sigma(K_i)=\operatorname{Arf}(K_i)=0$ and
      $\operatorname{TB}(K_i)\geq 65$.
\end{itemize}
Then $L$ is not smoothly slice in $K3$.
\end{proposition}

\begin{proof}
Let $D$ be a smooth $k$-slice disk for $K$ in punctured $K3$
and set $a=\sigma(K)+k/2$.
Under the first condition, $g_4(K)>0$ and the adjunction
inequality \cite[Equation~(1)]{MMP} gives
$a\geq \sigma(K)-g_4(K)+1\geq 39$.
Under the second and third conditions,
Theorem~\ref{thm:tb} and the evenness of $k$ give
$a\geq 39$ and $a\geq 33$, respectively.

Suppose that $L$ bounds disjoint smooth $k_i$-slice disks
$D_i$ in punctured K3, where $a_i=\sigma(K_i)+k_i/2$.
Since the intersection form of $K3$ is even and unimodular,
its reduction modulo two is alternating and nondegenerate.
Thus, $H_2(K3;\mathbb{Z}/2)$ is a $22$-dimensional
symplectic vector space. Since $L$ is a split link, the
classes $[D_i]$ are mutually orthogonal. Moreover,
$[D_i]^2\equiv 0\pmod{2}$ for each $i$. Hence their mod-two
reductions span an isotropic subspace, that is, a subspace
on which the intersection pairing vanishes identically.
Such a subspace has dimension at most $11$. Thus, there is
a nonempty subset $I$ such that $\sum_{i\in I}[D_i]$
is divisible by two.

Let $D_I$ be the boundary connected sum of these disks,
with boundary $K_I=\mathop{\#}_{i\in I}K_i$.
The Viro--Gilmer inequality
\cite[Theorem~3.6 and Remark~3.7]{MMP} gives
\[
 \left|\sigma(K_I)+\sigma(K3)-\frac{[D_I]^2}{2}\right|
 =\left|\sum_{i\in I}a_i+\sigma(K3)\right|
 \leq b_2(K3).
\]
Hence $\sum_{i\in I}a_i\leq 2b_2^-(K3)=38$.
Since each $a_i\geq 33$, we must have $I=\{i\}$ for some $i$,
and $K_i$ must satisfy the third condition.
In particular, $66\leq k_i\leq 76$.
Since $[D_i]$ is divisible by two and $K3$ is spin,
$D_i$ is characteristic.
The Arf-invariant obstruction \cite[Theorem~3.1]{MMP} gives
$(k_i-16)/8\equiv\operatorname{Arf}(K_i)=0\pmod{2}$.
Thus $16\mid k_i$, a contradiction.
\end{proof}

\begin{remark}
The Viro--Gilmer inequality and the Arf-invariant obstruction
also apply to locally flat disks. Smoothness enters through
the constraints on the self-intersections of smooth slice disks
given by the adjunction inequality or Theorem~\ref{thm:tb}.
\end{remark}


\begin{corollary}\label{cor:K3-topologically-slice-link}
Let $K_1,\ldots,K_{12}$ be topologically slice knots with $\operatorname{TB}(K_i)\ge65$ for each $i$.
Then their split union is topologically slice in $S^4$
but not smoothly slice in K3.
\end{corollary}

\begin{proof}
The split components bound disjoint locally flat disks in
$B^4$. Since topologically slice knots have vanishing
signature and Arf invariant, the smooth obstruction follows
from Proposition~\ref{prop:mixed-twelve}.
\end{proof}

There is a trade-off between the number of components and the complexity of the individual knots, as illustrated by the $20$-component split link of trefoils. By allowing thirteen components instead of twelve, we obtain examples with considerably simpler knots.

\begin{proposition}\label{prop:mixed-thirteen}
Let $L=K_1\sqcup\cdots\sqcup K_{13}$ be a split link. Suppose that,
for each $i$, at least one of the following holds:
\begin{itemize}
\item $\sigma(K_i)-g_4(K_i)\geq21$;
\item $\sigma(K_i)=0$ and $\operatorname{TB}(K_i)\geq43$;
\item $\sigma(K_i)=\operatorname{Arf}(K_i)=0$ and
      $\operatorname{TB}(K_i)\geq33$.
\end{itemize}
Then $L$ is not smoothly slice in $K3$.
\end{proposition}

\begin{proof}
Suppose that $L$ bounds disjoint smooth $k_i$-slice disks $D_i$
in punctured $K3$, and let $a_i=\sigma(K_i)+k_i/2$.
As in the proof of Proposition \ref{prop:mixed-twelve}, we have $a_i\geq22$ under either
of the first two conditions and $a_i\geq17$ under the third.

In this case, the isotropic argument gives at least two
linearly independent relations among the disk classes modulo two.
By adding these relations if necessary, we obtain a subset $I$
with $|I|\geq2$ such that $\sum_{i\in I}[D_i]$ is divisible by two.
Taking the boundary connected sum of the corresponding disks
and applying the Viro--Gilmer inequality as before, we obtain
$\sum_{i\in I}a_i\leq38$.

Since each $a_i\geq17$, and $a_i\geq22$ under either of the
first two conditions, we must have $|I|=2$, with both
components satisfying the third condition.
In particular, the boundary of $D_I$ has signature and Arf
invariant zero. Since $D_I$ is characteristic, the
Arf-invariant obstruction gives $16\mid\sum_{i\in I}k_i$.
Thus $\sum_{i\in I}a_i$ is a multiple of $8$ between
$34$ and $38$, a contradiction.
\end{proof}

Let $W=\operatorname{Wh}_0^+(\mathrm{RHT})$ be the positive
untwisted Whitehead double of the right-handed trefoil, and
put $J_N=\#^N W$. 

{
\renewcommand{\thetheorem}{\ref{cor:ns}}
\begin{corollary}
The split links $12J_{33}$ and $13J_{17}$ are both topologically slice in $S^4$ (thus topologically slice in $K3$) but not smoothly slice in $K3$. Moreover, each component of $13J_{17}$ is smoothly slice in $K3$.
\end{corollary}
\addtocounter{theorem}{-1}
}

\begin{proof}
Since $\Delta_W(t)=1$, the knots $J_N$ are topologically slice. Their split unions are therefore
topologically slice in $S^4$, and hence in $K3$.
The Legendrian Whitehead-double construction
\cite[Section~5.1]{BST} gives $\operatorname{TB}(W)\geq1$, and the
Legendrian connected-sum formula \cite{EH} gives
\[
 \operatorname{TB}(J_N)\geq N+(N-1)=2N-1.
\]
Thus $12J_{33}$ is obstructed by Proposition~\ref{prop:mixed-twelve},
and $13J_{17}$ by Proposition~\ref{prop:mixed-thirteen}.
Finally, changing the clasp crossing unknots $W$, so $u(J_{17})\leq17$.
Each component of $13J_{17}$ is smoothly slice in $K3$
\cite[Theorem~1.1]{MM}.
\end{proof}

\begin{remark}
The construction also extends to even elliptic surfaces.
For every even integer $n \geq 2$, there exist infinitely many
split links that are topologically slice in $S^4$ but not smoothly
slice in $E(n)$. Moreover, these links can be chosen so that every
component is smoothly slice in $E(n)$.
\end{remark}

The sliceness of suitable links detects the exotic smooth structure on symplectic homotopy $m \CP \# n \barCP$ with $m \equiv 3 \pmod{4}$ as follows.

\begin{theorem}
There exists an $(n+1)$-component link that is slice in $3\CP \# n \barCP$, but not slice in any symplectic homotopy $3\CP \# n \barCP$.
\end{theorem}

\begin{proof}
Let $L$ be the disjoint union of $(n+1)$-many right-handed trefoils. Then, by Theorem \ref{thm:b2-}, the link $L$ is not slice in any symplectic homotopy $3\CP \# n \barCP$. On the other hand, since the right-handed trefoil is slice in both $\CP$ and $\barCP$, it follows that $L$ is slice in $3\CP \# n\barCP$. 
\end{proof}

For instance, the link given by the disjoint union of $21$ right-handed trefoils is slice in $3\CP \# 20\barCP$, but not in $K3 \# \barCP$. Similarly, one can apply this strategy with fewer components on smaller $4$-manifolds, such as the infinite family of irreducible symplectic smooth structures on $3\CP \# n\barCP$ for $11 \le n \le 13$ constructed in  \cite{Park,ParkErratum}, and the irreducible symplectic homotopy $3\CP \# (2l+3)\barCP$ for $1 \le l \le 6$ as in \cite[Corollary 7 and \S 3.6]{ABP}.

{
\renewcommand{\thetheorem}{\ref{thm:link}}
\begin{theorem}
The two-component links $L_n=T(2,2n)$ are slice in $K3$ for arbitrarily large positive $n$ if and only if $K3$ contains smoothly embedded spheres whose self-intersection numbers are unbounded below.
\end{theorem}
\addtocounter{theorem}{-1}
}

\begin{proof}
Let $X^\circ=K3\setminus\operatorname{int}(B^4)$.
Suppose that $L_n=A\cup B$ bounds disjoint disks $D_A,D_B\subset X^\circ$,
and write $\alpha=[D_A]$ and $\beta=[D_B]$.
Orient $L_n$ so that
$\operatorname{lk}(A,B)=-n$, and hence $\alpha\cdot\beta=n$; see \cite[Figure~3]{MM24}.
By \cite[Lemma~5.1]{MM24}, the band in \cite[Figure~4 (left)]{MM24} gives a disk $\Delta$
representing $\alpha+\beta$ whose boundary is the unknot. The $k$-sliceness obstruction from Theorem~\ref{thm:tb} gives
$$
 -1=\operatorname{TB}(U)
 < -[\Delta]^2
 =-\alpha^2-\beta^2-2n,
$$
and thus $\alpha^2+\beta^2\leq -2n.$ Since $A$ and $B$ are unknotted, capping $D_A$ and $D_B$
individually gives embedded spheres of self-intersection number $\alpha^2$
and $\beta^2$. Thus at least one of them has square at most $-n$.

Conversely, puncturing an embedded sphere with self-intersection number $-m<0$
gives a disk bounded by the unknot.
This disk together with a normal push-off has boundary
$T(2,2m)=L_m$, so $L_m$ is slice.
\end{proof}

\begin{remark}
In \cite[Conjecture~1.3]{SS}, Stipsicz and Szab\'o conjecture that there is a universal constant $C$ such that every smoothly embedded sphere $S$ in a closed oriented smooth four-manifold $X$ with $b_2^+(X)>1$ and nontrivial Seiberg--Witten invariants satisfies $[S]^2\geq Cb_2(X).$ They suggest that one may take $C=-5$. For $K3$, this would give $[S]^2\geq -110$, and hence imply that $L_n$ is not slice for $n>110$. On the other hand, the $(-86)$-sphere constructed in \cite{SS} gives a slicing of $L_{86}$.
\end{remark}

\bibliography{k-slice}
\bibliographystyle{custom}

\end{document}